\documentclass[12pt]{amsart}
\usepackage[T1]{fontenc}

\usepackage[margin=4.2cm]{geometry}

\usepackage{amsfonts,latexsym,rawfonts,amsmath,amssymb,amsthm, mathrsfs, lscape,xypic}
\usepackage{verbatim}
\usepackage{stmaryrd}

\usepackage{lmodern,amsmath,amssymb,amsthm,mathtools,booktabs,array,microtype}
\usepackage[dvipsnames]{xcolor}
\usepackage[pagebackref=true,colorlinks=true,linkcolor=RoyalBlue,urlcolor=RoyalBlue,citecolor=RoyalBlue]{hyperref}
 
\newtheorem{theorem}{Theorem}[section]
\newtheorem{proposition}[theorem]{Proposition}
\newtheorem{lemma}[theorem]{Lemma}

\theoremstyle{remark}
\newcommand{\OO}{\mathcal O}
\newcommand{\PP}{\mathbb P}
\newcommand{\CC}{\mathbb C}
\newcommand{\vir}{\mathrm{vir}}
\DeclareMathOperator{\Ext}{Ext}
\DeclareMathOperator{\Aut}{Aut}
\DeclareMathOperator{\Spec}{Spec}

\DeclareMathOperator{\Hom}{Hom}

\DeclareMathOperator{\Gr}{Gr}
\newcommand{\LL}{\mathbb L}

\newcommand{\QQ}{\mathbb Q}
\newcommand{\cM}{\mathcal M}
\newcommand{\Ob}{\mathrm{Ob}}
\DeclareMathOperator{\rank}{rank}
\DeclareMathOperator{\vdim}{vdim}

\DeclareMathOperator{\SL}{SL}
\DeclareMathOperator{\PGL}{PGL}

\title[Examples of virtual classes on KSBA moduli]{Explicit virtual fundamental classes on KSBA moduli spaces of stable surfaces}
\author{Yunfeng Jiang}
\address{Department of Mathematics\\ University of Kansas\\ 405 Snow Hall 1460 Jayhawk Blvd\\Lawrence KS 66045 USA} 
\email{y.jiang@ku.edu}

\author{Hsian-Hua Tseng}
\address{Department of Mathematics\\ Ohio State University\\ 100 Math Tower, 231 West 18th Ave. \\ Columbus,  OH 43210\\ USA}
\email{hhtseng@math.ohio-state.edu}

\date{\today}
\begin{document}

\begin{abstract}
We compute several examples of virtual fundamental classes on specific KSBA moduli spaces over $\CC$. The calculation provides strong evidence for the construction of virtual fundamental classes using moduli stack of lci covers in \cite{J1}. 
\end{abstract}

\maketitle

\setcounter{tocdepth}{1}
\tableofcontents

\setcounter{section}{0}
\section{Introduction}

We work over $\CC$ and Chow groups are taken with $\QQ$-coefficients. 

For a surface, denote its volume by $K^2$, its holomorphic Euler characteristic by $\chi(\OO)$, and choose a positive integer $N$ divisible by its Cartier index. The {\em KSBA moduli stack} parametrizes stable surfaces in families, with fixed $K^2, \chi(\OO), N$, satisfying Koll\'ar's base-change condition for reflexive powers of the relative dualizing sheaf, see \cite{Kollar-Shepherd-Barron}. Write 
$$M:=\overline{M}_{K^2, \chi, N}$$ 
for this KSBA moduli stack. $M$ is highly singular, and very much reducible. The deformation of slc surfaces in the boundary of $M$ have higher obstruction spaces. Thus, deformation theory does not give $M$ a perfect obstruction theory, hence a virtual fundamental class on it usually does not exist. 

In \cite{J1} and \cite{J3}, the first named author developed two methods to construct the virtual fundamental class for $M$. See \cite{J2} for a survey. The first method is to use {\em lci cover Deligne-Mmuford stacks} of slc surfaces to construct a new moduli space $M^{\mathrm{lci}}$ of lci covers over $M$, 
$$M^{\mathrm{lci}}\to M,$$
and a perfect obstruction theory on $M^{\mathrm{lci}}$.  The second method is to use {\em bubbling surfaces} to give a new compactification $M^{\mathrm{Bub}}$ of $M^{\text{open}}$, the locus parametrizing smooth surfaces,
\begin{equation*}
\xymatrix{
 & M^{\mathrm{Bub}}\ar[d]\\
M^{\text{open}}\ar@{^{(}->}[r]\ar@{^{(}->}[ur]& M, 
}    
\end{equation*}
and virtual fundamental class on $M^{\mathrm{Bub}}$. Pushforwarding the virtual fundamental classes on $M^{\mathrm{lci}}$ and $M^{\mathrm{Bub}}$ gives a virtual fundamental class on $M$.

Although the smoothing of lci covers cannot control all the non-lci slc surface singularities in \cite{Kollar-Shepherd-Barron}, the moduli space of lci covers actually can control most of the slc surface singularities, see \cite{J1}. In this paper, we give several examples of the KSBA moduli spaces $M$ such that the virtual fundamental classes of the corresponding moduli spaces of lci covers $M^{\mathrm{lci}}$ can be calculated. Since there are few examples of KSBA moduli spaces of stable general type surfaces in the literature, see one on sextic hypersurfaces in \cite{Donaldson}, and moduli stack of Burniat surfaces and Campedelli surfaces in \cite{AP}, our examples provide strong evidence for the construction of  moduli space of lci covers in \cite{J1}. The moduli stack of Burniat surfaces will be calculated in \cite{AJ}. 

\subsection{Perfect obstruction theory.}
We summarize the construction of the perfect obstruction theory in \cite{J1}. 

Let $p:\mathcal X\to B$ be a proper flat lci family of tame Gorenstein surface stacks (lci covering Deligme-Mumford stacks in \cite{J1}) with \emph{reduced geometric fibers}, over a Deligne--Mumford stack $B$ locally of finite type. Relative duality turns the Kodaira--Spencer map into
\begin{equation}\label{eq:ks}
E=Rp_*(\mathbb L_{\mathcal X/B}\otimes\omega_p)[1]\longrightarrow\mathbb L_B,
\qquad
E^\vee_b=R\operatorname{Hom}_{\mathcal X_b}(\mathbb L_{\mathcal X_b},\OO_{\mathcal X_b})[1].
\end{equation}
Here $\omega_p$ is the dualizing \emph{sheaf}; equivalently one takes the dualizing complex $\omega_p[2]$ with exterior shift $[-1]$. Write $T_b^i=\Ext^i_{\mathcal X_b}(\mathbb L_{\mathcal X_b},\OO_{\mathcal X_b})$. By the lci hypothesis, local cotangent cohomology are possibly nonzero only in degrees zero and one. Reducedness in characteristic zero gives generic smoothness of each component, so the degree-one sheaf is supported in dimension at most one. By tameness, pushforward to the coarse space is exact; the local-to-global spectral sequence now gives $T_b^i=0$ for $i\ge3$. The dual fiber in \eqref{eq:ks} has cohomology $T_b^0,T_b^1,T_b^2$ in degrees $-1,0,1$. Proper pushforward of the relative perfect complex and the fiberwise Tor-amplitude criterion therefore give amplitude $[-1,0]$ for $E$ if $T_b^0=0$ on every fiber.

To obtain a perfect obstruction theory, one must also verify that the map: $h^0(E)\to h^0(\mathbb L_B)$ is an isomorphism and $h^{-1}(E)\to h^{-1}(\mathbb L_B)$ is surjective. For the universal surface deformation problem, this is the infinitesimal lifting criterion \cite[Proposition~6.1]{BF}; on a smooth base, it suffices here to verify the tangent comparison on every fiber, since $h^{-1}(\mathbb L_B)=0$. The excess formula then gives
\begin{equation}\label{eq:euler}
[B]^{\vir}=c_{\mathrm{top}}\bigl(h^1(E^\vee)\bigr)\cap[B]
\end{equation}
when the obstruction sheaf is a vector bundle. 

\begin{lemma}\label{lem:isolated}
Let $S$ be a stable surface with lci canonical covering stack $\mathfrak S$. Put
$T^i=\Ext^i_{\mathfrak S}(\mathbb L_{\mathfrak S},\OO_{\mathfrak S})$ and $G=\Aut(S)$. If $T^1=0$, then the connected KSBA component of $S$ is $BG$. If in addition $T^0=0$, the natural obstruction theory on $BG$ is $(T^2)^\vee[1]\to0$, with the $G$-action on $T^2$. Its virtual degree is $1/|G|$ when $T^2=0$; for $T^2\ne0$ its virtual class is zero in rational Chow.
\end{lemma}
\begin{proof}
The index-one construction identifies first-order KSBA deformations of $S$ with deformations of $\mathfrak S$ \cite[\S4]{J1}. In an \'etale chart, the maximal ideal at a lift of $S$ has $\mathfrak m/\mathfrak m^2=0$. By Nakayama, the local ring is $\CC$; the residual gerbe is open. It is closed as well, since its image is a closed point in the coarse moduli space. Its cotangent complex is zero because $G$ is finite \'etale. Under $T^0=0$, formula \eqref{eq:ks} gives the asserted complex on $BG$. The virtual dimension is $-\dim T^2$ and the negative-dimensional rational Chow groups of $BG$ vanish (pull back to the finite \'etale atlas $\Spec\CC\to BG$).
\end{proof}


In the following examples,  the Fermat and weighted hypersurface examples use positive rational $K^2$; the other examples also meet the integral-volume convention in \cite[\S3.4]{J1} and \cite[\S2]{J3}. Lemma \ref{lem:isolated} will be applied to the examples in Section \ref{sec:glued}, Section \ref{sec:Fermat_quotient}, and Section \ref{sec:loop}.

\subsection{Outline}
In Section \ref{sec:campedelli-example}, we calculate the tautological invariants defined in \cite{J1} for the moduli stack of Campedelli surfaces. The moduli space was constructed in \cite{AP}. There exists only one strictly lc (simple elliptic) singularity $(S,x)$ with embedded dimension $8$, whose lci cover is a degree $4$ simple elliptic singularity which is lci. The moduli stack $\mathcal B$ of lci covers is smooth.

In Section \ref{sec:glued}, we give an example of self-glued surface $S$ such that its deformation and obstruction are zero, hence its KSBA moduli stack is the classifying stack $B\Aut(S)$. 

In Section \ref{sec:product_curve}, we revisit the example of product of curves studied in \cite{Alexeev}. We calculate its obstruction bundle and the zero virtual fundamental cycle. 

In Section \ref{sec:Ksquare1}, we study the KSBA moduli stacks of Gorenstein slc surfaces with $K^2=1$ and $\chi=2$ or $3$. This moduli stack was constructed in \cite{FPR}.

In Section \ref{sec:Fermat_quotient}, we give an example of stable surface $S$, which is a Fermat hypersurface  with non-integral volume. Its component in the  KSBA moduli stack is $B\Aut(S)$.

In Section \ref{sec:loop}, we show that a degree $159$ hypersurface of loop type, introduced by Koll\'ar, inside a weighted projective space is KSBA stable, and its index-one covering stack is rigid. The automorphism group is trivial, so that the KSBA moduli stack is just a point. 

In Section \ref{sec:double-covers}, we study the moduli stack $\cM_b^{\mathrm{pl}}$ of double covers of $\PP^2$ branched along smooth curves of degree $2b$, where $b\ge5$, and the moduli stack $\cM_{a,b}^{\mathrm{qd}}$ of double covers of $Q=\PP^1\times\PP^1$ branched along smooth curves of bidegree $(2a,2b)$, where $a,b\ge3$. Their KSBA moduli stacks are open and the virtual classes are calculated. We cannot construct the full component of their closure in the KSBA moduli stack. It is interesting to understand the slc degeneration of the double covers in the moduli stack $\cM_b^{\mathrm{pl}}$ and $\cM_{a,b}^{\mathrm{qd}}$. 

\subsection*{Acknowledgments}
Y. J. would like to thank Professor Simon Donaldson for suggesting the projects on virtual class of KSBA moduli spaces. Y. J. is partially supported by NSF DMS-2401484, a Simon Collaboration Grant, and the College Black-Babcock Professorship Funds from University of Kansas.

The development and writing of this paper benefited from GPT-6 Astra.

\section{The classical Campedelli surfaces}\label{sec:campedelli-example}

Let 
$$\mathcal C\subset M$$ 
be the reduced closure in KSBA moduli stack $M$ of the smooth classical Campedelli
surfaces with fundamental group $(\mathbb Z/2)^3$. This is a proper irreducible component; its coarse space is a finite quotient of the space of ordered seven-line arrangements described below \cite[Theorems 1 and 3.2]{AP}. We do not assume that it is a connected component of the full KSBA stack $M$ \cite[Remark 1.1]{AP}. The kappa classes $\kappa_i$ and their relations were calculated in \cite{Alexeev}.

\begin{theorem}\label{thm:campedelli-example}
There is a smooth proper moduli stack $\mathcal B$ of lci covering DM stacks and a proper morphism $c:\mathcal B\to\mathcal C$ of generic stack degree one. The perfect obstruction theory on $\mathcal B$ is its cotangent bundle. On the unrigidified surface stack,
\[
 c_*[\mathcal B]^{\rm vir}=[\mathcal C]\in A_6(\mathcal C)_{\mathbb Q},
 \qquad
 \int_{[\mathcal C]}\kappa_1^6=\frac{295}{32}.
\]
Here $\kappa_1=p_*(K_{\mathcal X/\mathcal C}^3)$ is the first Kappa class in $A_1(\mathcal C)$, and $p: \mathcal X\to \mathcal C$ is the universal family.
\end{theorem}
\begin{proof}
\textit{The parameter stack.}
Label seven coordinates by $A\setminus\{0\}$, where $A=\mathbb F_2^3$. Let $U\subset\Gr(3,7)$ consist of planes $\Lambda\subset\PP^6_y$ on which the seven coordinate hyperplanes cut lines, with at most two coincident and at most four through any point, counted with multiplicity. Put $T_y=\mathbb G_m^7/\mathbb G_m$. A rank-three matrix with seven nonzero rows describes both the plane and its seven linear forms. Column operations change its frame and row scalings rescale the forms, so
\[
 [U/T_y]=F=((\PP^2)^\vee)^7/\!\!/\operatorname{PGL}_3
\]
for the symmetric linearization. Stability equals semistability here, and the labeled action is free \cite[Theorem 3.2]{AP}; thus $F$ is a smooth projective sixfold and $U\to F$ is a $T_y$-torsor.

The finite flat map $q:\PP^6_z\to\PP^6_y$, $y_a=z_a^2$, has sign group 
$D=\mathbb F_2^7/\langle\mathbf1\rangle$. The map $D\to A$, $e_a\mapsto a$, is well defined since $\sum_{a\ne0}a=0$. Its kernel $G$ consists of the eight sign changes $z_a\mapsto(-1)^{b(a)}z_a$, $b\in A^*$: the four labels on which a nonzero $b$ is odd sum to zero, and the sign changes are projectively distinct. Let $T_z$ be the diagonal projective torus acting on $U$ by squaring, and set
\[
\Gamma=\operatorname{GL}(A),\qquad N_0=T_z\rtimes\Gamma,
\quad
N=(T_z/G)\rtimes\Gamma,\qquad \mathcal B=[U/N].
\]
The kernel of $T_z/G\to T_y$ is $D/G=A$. Before relabeling, the quotient is the gerbe of lifts of the torsor $U\to F$ through this isogeny; locally it is $BA\times F$. Hence $\mathcal B$ is a smooth proper DM stack with relative geometric inertia of order eight over $[F/\Gamma]$.

\textit{The covering family and its relative index.}
Over $U$, let $P$ be the universal plane, $Y=q^{-1}(P)$, and $f:Y\to X=Y/G$, $\pi:X\to P$ the quotient maps. The composite $\pi\circ f$ is finite flat, and $Y$ is cut out by four diagonal quadrics obtained by flat pullback of the equations of $P$. In particular $Y\to U$ is flat and lci, with $\omega_{Y_u}=\OO_{Y_u}(1)$ on each geometric fiber. The sign inertia of the coordinate roots projects to the labels $a\in A$. Taking the $G$-invariant products of roots gives the abelian cover of \cite[\S3]{AP}, including for repeated lines. The fibers $X_u$ are stable with $2K_{X_u}=\pi_u^*\OO_{P_u}(1)$, $K_{X_u}^2=2$ and $\chi(\OO_{X_u})=1$. The fibers of $Y$ are slc as well: they are Cohen--Macaulay, generically \'etale over the plane, and have at worst ordinary double crossings in codimension one (a doubled line gives $z_i^2=z_j^2$ up to units). On the normalization, the canonical divisor plus conductor is the pullback of $K_{P_u}+\tfrac12\sum_a D_a$; the finite-cover discrepancy formula then gives log canonicity from that of the arrangement pair.

Each nontrivial $g\in G$ has eigenblocks of sizes four and three. Its fixed points project to intersections of at least three labeled lines, a finite set on each fiber. Thus $\rho:\mathcal Y=[Y/G]\to X$ is an isomorphism off a locus finite on fibers. To verify the Koll\'ar condition set $M_m=(f_*\omega_{Y/U}^{\otimes m})^G$. The Reynolds projector makes $\pi_*M_m$ a direct summand of $(\pi\circ f)_*\omega_{Y/U}^{\otimes m}$, locally free on $P$ since $\pi \circ f$ is finite and flat. The construction commutes with arbitrary base change; in particular $M_0=\OO_X$ and $X\to U$ is flat. Away from the image on $P$ of the nonfree locus, \'etale descent identifies $M_m$ with the $m$th canonical power. The omitted locus has codimension at least two on every plane fiber. The locally free sheaf $\pi_*M_m$ on the smooth plane family has relative depth at least two there, also after base change. Finite pushforward and relative Hartogs extension therefore identify $M_m=\omega_{X/U}^{[m]}$ compatibly with base change.

Invertibility of the square is a separate point. Every geometric stabilizer of $\mathcal Y$ is a subgroup of the exponent-two group $G$, so acts trivially on the fiber of 
$\omega_{\mathcal Y/U}^{\otimes2}$. By tame coarse-space descent \cite[Theorem 10.3]{Alper}, there is a line bundle $L$ on $X$ with $\rho^*L=\omega_{\mathcal Y/U}^{\otimes2}$. The projection formula gives $L=\rho_*\omega_{\mathcal Y/U}^{\otimes2}=M_2=\omega_{X/U}^{[2]}$. This proves a uniform relative index dividing two; the identification persists after base change by the preceding description of $M_2$.

The universal family over $\mathcal B$ is $[Y/N_0]\to[U/N]$, with geometric fibers $[Y_u/G]$. The $N$-equivariant coarse family gives a KSBA morphism, proper because $\mathcal B$ is proper and KSBA is separated. Its image is the closure $\mathcal C$ by density of general arrangements; it factors through the reduced closure since $\mathcal B$ is reduced. This proves that $\mathcal B$ is the moduli stack of lci covers in \cite{J1}.

It is worth mentioning that in the list table in \cite[arXiv-version1]{AP}, the only non-lci lc singularities $(S,x)$ of boundary surfaces in $\mathcal C$ are simple elliptic singularities of degree $8$. Since the embedded dimension of $(S,x)$ is $8$, the singularity is not lci. The lci cover is a degree $4$ simple elliptic singularity $(\widetilde S, x)$ such that the quotient $(\widetilde S,x)/\mu_2=(S,x)$. In the above construction of the stack $\mathcal B=[Y/N]$, the double cover was already constructed in the beginning construction. Thus, the fiber stacks $[Y_u/G]$ already take into account of the lci cover $[(\widetilde S,x)/\mu_2]$ of this non-lci singularity. 

\textit{Kodaira--Spencer and generic degree.}
On a fiber, abbreviated $Y$, cotangent cohomology of $[Y/G]$ is $\Ext^i_Y(\LL_Y,\OO_Y)^G$: its atlas is an \'etale $G$-torsor even at coarse fixed points, and invariants are exact. Write $W$ for the four-dimensional equation space. The dual cotangent complex of $Y$ is
$[T_{\PP^6}|_Y\to W^\vee\otimes\OO_Y(2)]$. The Koszul resolution gives $H^1(\OO_Y(j))=0$ for all $j$. In the Euler sequence, the map $H^2(\OO_Y)\to H^2(\OO_Y(1))^{\oplus7}$ is an isomorphism: its dual sends the standard basis to the seven canonical coordinates. Consequently
$H^1(T_{\PP^6}|_Y)=H^2(T_{\PP^6}|_Y)=0$, and $H^2(\OO_Y(2))=0$ by duality. Hence $\Ext^{\ge2}_Y(\LL_Y,\OO_Y)=0$.

The seven distinct coordinate characters imply that the invariant quadrics are the seven squares, and the invariant projective vector fields are the six diagonal ones. The invariant tangent calculation thus gives
\[
\bigl[\operatorname{Lie}(T_z)\longrightarrow \Hom(W,\CC^7/W)\bigr],
\]
with injective first map since the stabilizer of the plane in the acting torus is finite. Varying the Grassmannian equation space is exactly the embedded Kodaira--Spencer map, and quotienting by the torus removes the ambient vector fields (squaring induces an isomorphism on Lie algebras).
Thus, the tangent map is an isomorphism on every fiber. Since the surface complex is perfect with fiber cohomology concentrated in degree zero, \eqref{eq:ks} identifies it with $\Omega_{\mathcal B}$ and gives $[\mathcal B]^{\rm vir}=[\mathcal B]$.

For a general arrangement, the lines are distinct with no triple point, so $Y$ is smooth and $G$ acts freely. By Lefschetz, $Y$ is simply connected; hence $Y\to X$ is the universal \'etale cover. Isomorphisms lift uniquely up to $G$ and act projectively on the canonical coordinates of $Y$. The projective normalizer of $G$ is $N_0$: conjugacy permutes the characters by an automorphism, possibly followed by a scalar character twist. The only omitted weight is the trivial one, so such a twist must be trivial. Thus the normalizer permutes eigenlines by $\Gamma$ and rescales them. Conversely all those transformations normalize $G$. This identifies the general presentations and their automorphisms on both sides; in particular the generic inertia is $D/G$ on each side, since a general configuration has no symmetry of its lines. The generic stack degree is one, proving the cycle equality.

\textit{The intersection number.}
Operationally, $\kappa_1$ acts by 
$$\alpha\mapsto p_*(c_1(K_{\mathcal X/\mathcal C})^3\cap p^*\alpha),$$ 
after each base change, using a Cartier multiple and rational coefficients. By the projection formula, it suffices to compute on $\mathcal B$. For the ordered configuration, use the $\operatorname{SL}_3$-equivariant plane bundle. Write $h$ for its hyperplane class and $s=\sum_a z_a$ for the sum of hyperplane classes of the seven dual points. The branch line $D_a$ has class $h+z_a$, so the relative log canonical class of the pair is $(h+s)/2$. Plane pushforward sends $h^2$ to $1$ and $h^3$ to $0$ (the determinant is
trivial). Hence $8\kappa_{1,\mathrm{pair}}=3s$, as in \cite[Theorem 6.6]{Alexeev}. The surface cover has degree eight and its relative canonical class is the log pullback; therefore its $\kappa_1$ pulls back from $3s=-K_F$. The last equality follows by descending the anticanonical polarization $\OO(3,\dots,3)$ through the free $\operatorname{PGL}_3$ quotient.

A direct adjunction computation verifies this even on repeated-line fibers. Lift the ordered diagonal torus in the $z$-coordinates to its determinant-one cover, which detects rational Chow classes by finite-gerbe pullback. The coordinate representations $V_z$ and $V_y$ (the latter with squared characters) both have trivial determinant. With projective spaces of lines, let $H=c_1(\OO_{\PP(V_z)}(1))$, and let $u=c_1(W^\vee)$ for the tautological rank-$4$ bundle of equations $W\subset V_y^*\otimes\OO$. Then $Y$ is the regular zero scheme of $W^\vee\otimes\OO(2)$, giving
\[
K_{Y/U}=H+u,\qquad [Y]=16H^4+8u H^3+ \text{terms of base codimension at least two}
\]
on this equivariant chart. The map $Y\to X$ has degree eight and is \'etale in codimension one. Projective bundle pushforward sends $H^6$ to $1$ and $H^7$ to $0$, whence 
$\kappa_{1,X}=(3\cdot16+8)u/8=7u$. This is $c_1(\Hom(W,V_y^*/W))$, which descends to $-K_F$ since the torus adjoint representation is trivial.

Set $$h(k)=h^0(F,-kK_F).$$ 
The unstable complement in the configuration space has codimension at least two: three coincident points impose four conditions and five collinear ones impose three. Therefore invariant sections extend, and $h(k)$ is the multiplicity of $\det^{7k}$ in 
$(\operatorname{Sym}^{3k}\CC^3)^{\otimes7}$. Pieri's rule adds a horizontal $3k$-strip seven times from the empty partition to $(7k,7k,7k)$. Equivalently, with $H_r=\sum_{a+b+c=r} x^a y^b z^c$ over nonnegative exponents, the Weyl alternant extracts
\[
 h(k)=[x^{7k+2}y^{7k+1}z^{7k}](x-y)(x-z)(y-z)H_{3k}^7 .
\]
Both calculations give $1,225,4411,32425,145041,481111,1307125$ for $0\le k\le6$. Kodaira vanishing on the Fano sixfold identifies $h(k)$ with its Hilbert polynomial there.

Lemma \ref{lem_KF_square} gives $(-K_F)^6=12390$. Let
\[
\Gamma=\mathrm{GL}_3(\mathbb F_2),\qquad |\Gamma|=(8-1)(8-2)(8-4)=168.
\]
For simplicity, put $L=\OO_F(-K_F)$. Label the seven branch lines by $A\setminus\{0\}$. Relabeling by $\Gamma$ gives the quotient stack $[F/\Gamma]$. The unrigidified covering presentation stack $\mathcal B$ is a gerbe over this quotient with relative geometric stabilizer $A$: the deck transformations of the degree-$8$ cover are kept. The band is twisted by the relabeling action, which does not change its order $8$. For the pullback $\alpha$ of $c_1(L)$, integration consequently gives 
\begin{equation}\label{eq:normalization}
\int_{\mathcal B}\alpha^6
 =\frac{1}{8}\int_{[F/\Gamma]}c_1(L)^6
 =\frac{1}{8\cdot168}\int_Fc_1(L)^6
 =\frac{295}{32}.
\end{equation}
The factor $168$ comes from the finite quotient and the factor $8$ from the generic deck inertia. Neither belongs in $(-K_F)^6$ itself.

For completeness, the tautological class in this normalization is $\kappa_1=\alpha$. Work over a common pullback $T$ of $\mathcal B$ and the $\mathrm{SL}_3$ lift of the ordered configuration space. The latter is the $\mu_3$-gerbe $[U/\mathrm{SL}_3]\to F$, whose pullback detects rational Chow classes. This chart supplies the universal plane and the individual hyperplane line bundles; it does not introduce an extra factor of three in \eqref{eq:normalization}. Write $h$ for the plane hyperplane class and $s=\sum_{i=1}^7 z_i$, where $z_i$ are the hyperplane classes of the seven dual points. The universal branch line $D_i$ has class $h+z_i$. Since the standard rank-$3$ representation has trivial determinant, the relative canonical class of the plane is $-3h$, and hence
\[
K_{P/T}+\frac12\sum_iD_i=\frac{h+s}{2}.
\]
The degree-$8$ Campedelli cover has relative canonical class equal to the pullback of this log canonical class. The abelian-cover Hurwitz formula applies also to the deminormal boundary \cite[Lemma~2.10]{AP}; on the smooth atlas of the covering construction, it gives the relative identity by subtracting the base canonical class. For the plane projection $p$, the projective bundle formula gives $p_*h^2=1$, $p_*h^3=0$, and $p_*1=p_*h=0$. Therefore,
\[
\kappa_1 =8p_*\left(\frac{h+s}{2}\right)^3=p_*(h+s)^3=3s=c_1(L).
\]
Although the individual $z_i$ and $s$ are defined on the lift, $3s$ descends to $c_1(L)$. Thus \eqref{eq:normalization} is the $\kappa_1^6$-degree on the unrigidified covering presentation. Under a proper map of generic stack degree one from this presentation to the reduced Campedelli KSBA closure, ordinary cycle pushforward and the projection formula give the same degree on that closure. This last statement specifies the normalization; the construction of an obstruction theory is a separate issue from the intersection calculation proved here.
\end{proof}

\begin{lemma}\label{lem_KF_square}
Let $L=\OO_F(-K_F)$. For every integer $k$, the $k$-anticanonical Euler characteristic is
\begin{equation}\label{eq:polynomial}
\chi(F,L^k)=1+7k(k+1)+\frac{217}{12}k^2(k+1)^2+\frac{413}{24}k^3(k+1)^3.
\end{equation}
For $k\ge0$, this is $h^0(F,L^k)$. In particular,
\[
(-K_F)^6=12390.
\]
\end{lemma}
\begin{proof}
As before, set $h(k)=h^0(F,L^k)$ for $k\ge0$. Since $Y$ is smooth and $Y\setminus U$ has codimension at least two, sections of the line bundle in
$$q^*L\simeq\OO_Y(3,\ldots,3)|_U\otimes(\det V)^{-7}.$$ 
extend uniquely from $U$ to $Y$. Descent and K\"unneth therefore give
\begin{align}
h(k)
=\dim\left[(\mathrm{Sym}^{3k}V)^{\otimes 7}\otimes(\det V)^{-7k}\right]^{\mathrm{GL}(V)}
=\mathrm{mult}\left((\det V)^{7k}(\mathrm{Sym}^{3k}V)^{\otimes7}\right).
 \label{eq:multiplicity}
\end{align}
The highest weight to extract is $(7k,7k,7k)$.

For an explicit calculation, define the complete homogeneous polynomial
\[
H_r(x,y,z)=\sum_{\substack{a,b,c\ge0\\a+b+c=r}}x^ay^bz^c.
\]
It is the character of $\mathrm{Sym}^rV$. If $s_\lambda$ is the Schur character for a partition $\lambda$ with at most three parts, its alternant formula is 
\[
(x-y)(x-z)(y-z)s_\lambda(x,y,z)=\det(x_i^{\lambda_j+3-j})_{1\le i,j\le3},
\qquad 
(x_1,x_2,x_3)=(x,y,z).
\]
The exponents $\lambda_1+2,\lambda_2+1,\lambda_3$ are strictly decreasing. Consequently, the coefficient of $x^{7k+2}y^{7k+1}z^{7k}$ in this alternant is $1$ for $\lambda=(7k,7k,7k)$ and $0$ for every other partition. Expanding the character $H_{3k}^7$ in Schur characters proves
\begin{equation}\label{eq:alternant}
h(k)=[x^{7k+2}y^{7k+1}z^{7k}](x-y)(x-z)(y-z)H_{3k}(x,y,z)^7.
\end{equation}
These standard character identities can be found in e.g. \cite[Chapter~I, \S3]{Macdonald}.

\noindent\textit{An explicit integer recurrence.}
For nonnegative integers $r,j$, put
\[
C_{r,j}(A,B,C)=[x^Ay^Bz^C]H_r(x,y,z)^j.
\]
Set $C_{r,0}(0,0,0)=1$, with every other initial values $0$. Multiplication by $H_r$ gives the finite recurrence
\begin{equation}\label{eq:recurrence}
C_{r,j}(A,B,C)=\sum_{a=0}^r\sum_{b=0}^{r-a} C_{r,j-1}(A-a,B-b,C-r+a+b),
\end{equation}
where any entry with a negative argument is $0$. Equivalently, $C_{r,j}(A,B,C)$ counts nonnegative integer $j\times3$ matrices with every row sum $r$ and column sums $A,B,C$ respectively. This interpretation also proves \eqref{eq:recurrence} directly by removing the last row.

Write $C_r=C_{r,7}$. Since
\[
(x-y)(x-z)(y-z)=x^2y-x^2z-xy^2+xz^2+y^2z-yz^2,
\]
formula \eqref{eq:alternant}, together with the symmetry of $C_r$, gives, for $r=3k$ and $q=7k$,
\begin{align}
h(k)={}&C_r(q,q,q)-2C_r(q+1,q,q-1)+C_r(q+2,q-1,q-1)\notag\\
 &+C_r(q+1,q+1,q-2) -C_r(q+2,q,q-2).\label{eq:five-terms}
\end{align}
The five coefficient values needed for $k=1,2,3$ are given in the table below. 
\begin{center}
\small
\setlength{\tabcolsep}{5pt}
\begin{tabular}{crrrrr}
\toprule
$k$ & $C_r(q,q,q)$ & $C_r(q+1,q,q-1)$ &
$C_r(q+2,q-1,q-1)$ & $C_r(q+1,q+1,q-2)$ & $C_r(q+2,q,q-2)$\\
\midrule
1 & 248137 & 228151 & 195139 & 189924 & 176673\\
2 & 112437424 & 109294192 & 103512892 & 102986240 & 100343761\\
3 & 6355123258 & 6265373009 & 6094839541 & 6083914151 & 6003098507\\
\bottomrule
\end{tabular}
\end{center}
Each row is obtained from the initial condition by seven applications of \eqref{eq:recurrence}.
For example,
\[
h(1)=248137-2(228151)+195139+189924-176673=225.
\]
For the other two rows, \eqref{eq:five-terms} gives
\begin{align*}
h(2)&=112437424-2(109294192)+103512892+102986240-100343761=4411,\\
h(3)&=6355123258-2(6265373009)+6094839541+6083914151-6003098507=32425.
\end{align*}
Together with $h(0)=1$, these are already sufficient to determine the Hilbert polynomial using Serre duality. For comparison with the direct sixth-difference calculation, the same recurrence gives
\begin{equation}\label{eq:seven-values}
\begin{array}{|c|r|r|r|r|r|r|r|}
\hline
k&0&1&2&3&4&5&6\\\hline
h(k)&1&225&4411&32425&145041&481111&1307125\\
\hline
\end{array}
\end{equation}

\noindent\textit{Riemann--Roch and the intersection number.}

For $k\ge0$, the definition of $L$ gives $L^k=K_F\otimes L^{k+1}$. Kodaira vanishing applies because $L^{k+1}$ is ample, so $H^i(F,L^k)=0$ for $i>0$, including when $k=0$. Thus
\[
h(k)=P(k):=\chi(F,L^k), \qquad k\ge 0.
\]
Write $\ell=c_1(L)$. Hirzebruch--Riemann--Roch gives
\begin{equation}\label{eq:RR}
P(k)=\int_F e^{k\ell}\mathrm{td}(T_F)
=\sum_{j=0}^6\frac{k^j}{j!}\int_F\ell^j\mathrm{td}_{6-j}(T_F).
\end{equation}
Here $\mathrm{td}_i$ denotes the codimension-$i$ part of the Todd class; see e.g. 
\cite[Tag~02UO]{Stacks}. In particular, $P$ has degree at most $6$ and
\begin{equation}\label{eq:leading}
[k^6]P(k)=\frac{1}{6!}\int_F\ell^6=\frac{(-K_F)^6}{720}.
\end{equation}
The section counts above are given by invariant theory; the role of Riemann--Roch is to identify their polynomial and its leading coefficient.

Serre duality in dimension $6$ gives, for every integer $k$,
\[
\chi(F,L^k)=\chi(F,K_F\otimes L^{-k})=\chi(F,L^{-k-1}).
\]
Hence $P(k)=P(-k-1)$. Translating the variable by $1/2$ makes this an even polynomial; equivalently, $P$ is a polynomial of degree at most three in $u=k(k+1)$. Since $P(0)=1$, write
\[
P(k)=1+A u+B u^2+C u^3.
\]
Substitution of $P(1)=225$, $P(2)=4411$, and $P(3)=32425$ yields
\[
\begin{cases}
2A+4B+8C=224,\\
6A+36B+216C=4410,\\
12A+144B+1728C=32424.
\end{cases}
\]
It follows that
\[
C=\frac{413}{24},\qquad B=\frac{217}{12},\qquad A=7.
\]
This proves \eqref{eq:polynomial}. Its expanded form is
\[
P(k)=\frac{413k^6+1239k^5+1673k^4+1281k^3+602k^2+168k+24}{24}.
\]
Equation \eqref{eq:leading} now proves Lemma~\ref{lem_KF_square}:
\[
(-K_F)^6=720\cdot\frac{413}{24}=12390.
\]

\noindent\textit{The equivalent sixth-difference computation.}
Let $\Delta f(k)=f(k+1)-f(k)$. A polynomial of degree at most $6$ satisfies 
$\Delta^6P(0)=6![k^6]P(k)$. Therefore \eqref{eq:leading} and \eqref{eq:seven-values} give
\begin{align*}
(-K_F)^6
 &=h(6)-6h(5)+15h(4)-20h(3)+15h(2)-6h(1)+h(0)\\
 &=1307125-6(481111)+15(145041)-20(32425)+15(4411)-6(225)+1\\
 &=12390.
\end{align*}
There is no further factor of $6!$ after taking the sixth difference.
\end{proof}

\section{A self-glued surface of virtual degree $1/5$}
\label{sec:glued}
We construct an irreducible, nonnormal stable surface $X$ with $$(K_X^2,\chi(\mathcal O_X))=(5,1).$$ 
Its whole KSBA component is $B\mu_5$.

\subsection{Conductor gluing.}
Let $$Y=\overline M_{0,5}$$ 
be the degree-$5$ del Pezzo surface and $D$ its reduced boundary. Label its ten $(-1)$-curves $D_a$ by
\[
\begin{array}{|c|r|r|r|r|r|r|r|r|r|r|}
\hline
a&0&1&2&3&4&5&6&7&8&9\\ \hline
&01&02&03&04&12&13&14&23&24&34\\
\hline
\end{array}
\]
Two curves meet precisely when their labels are disjoint, and then transversally at one point $(a,b)$. There are no triple intersections. In the blowup of $\mathbb P^2$ at a projective frame, $D$ consists of the four exceptional lines and the strict transforms of the six joining lines;
thus $D\sim-2K_Y$. Pair the curves by $M=(0\ 1)(2\ 5)(3\ 9)(4\ 6)(7\ 8)$. On each pair glue by the unique projectivity matching the marked corners in the following rows:
\[
\begin{array}{c|ccc}
p_1&(0,7)&(1,5)&(2,8)\\
\hline
p_2&(3,7)&(1,9)&(0,8)\\
\hline
p_3&(3,4)&(0,9)&(1,6)\\
\hline
p_4&(6,7)&(2,4)&(5,8)\\
\hline
p_5&(4,9)&(3,5)&(2,6).
\end{array}
\]
Each of the fifteen corners occurs once, and every corner on $D_a$ has exactly one partner on $D_{M(a)}$ in its row. The resulting involution on the normalized conductor is fixed-point-free and preserves the different, which consists of the three marked points of each line. Since $K_Y+D=-K_Y$ is ample up to linear equivalence, the gluing theorem (see \cite[Theorem~5.13]{Kollar}, \cite[Theorem~2.2]{FPRglue}) gives a stable surface $X$ with normalization 
$$\nu:Y\to X.$$

At each $p_j$ the three planes are glued cyclically along their axes. Choose a uniformizer on each axis and lift each pair to coordinates on its plane. Triples of formal power series with matching restrictions then form the ring $\mathbb C[[x,y,z]]/(xyz)$. Away from the five triples, the singularities are ordinary double crossings. Thus $X$ is Gorenstein and lci. Pullback of $K_X$ gives $K_Y+D$, so $K_X^2=5$. In the normalization sequence, signed differences impose agreement along five double lines, with one relation among the three differences at each triple. Hence
$\chi(\mathcal O_X)=\chi(\mathcal O_Y)-5\chi(\mathcal O_{\mathbb P^1})+5=1$.

\subsection{Locally trivial deformations.}
Write $C_e\simeq\mathbb P^1$ for the double line with $e=\{a,M(a)\}$, $P_e$ for its three marked points, and $j_e:C_e\to X$ for its finite map. Tangential differences along paired branches give
\[
0\longrightarrow T_X\longrightarrow \nu_*T_Y(-\log D)
 \longrightarrow \bigoplus_e (j_e)_*T_{C_e}(-P_e)\longrightarrow 0 .
\]
At a triple, a logarithmic vector field on a plane with axes $x,y$ has the form $xA\partial_x+yB\partial_y$. Its two tangential restrictions are independent vector fields vanishing at the origin. This proves local surjectivity; vanishing of the differences is exactly the condition for descent. At ordinary double points, the same argument uses a single axis. The right-hand terms are acyclic, as are the ten normal lines $N_a=N_{D_a/Y}\simeq\mathcal O(-1)$ in
$T_Y/T_Y(-\log D)$.

For the blowup $b:Y\to\mathbb P^2$ at the frame $Z$, one has $b_*T_Y=T_{\mathbb P^2}\otimes I_Z$: a vector field lifts to the blowup exactly when it preserves the ideals of the four points. For an exceptional line $E$, the tangent--normal sequence splits since $H^1(E,\mathcal O_E(3))=0$. As $I_E^n/I_E^{n+1}=\mathcal O_E(n)$,
\[
T_Y|_E\otimes(I_E^n/I_E^{n+1})=\mathcal O_E(n+2)\oplus\mathcal O_E(n-1),\qquad n\ge 0.
\]
Its $H^1$ vanishes for every $n$, so the successive infinitesimal neighborhoods and formal functions give $R^1b_*T_Y=0$. Evaluation of $H^0(T_{\mathbb P^2})$ at the frame is an isomorphism between $8$-dimensional spaces: its kernel is the Lie algebra of the trivial frame stabilizer. The Euler sequence gives $H^{>0}(T_{\mathbb P^2})=0$, whence $H^i(T_Y)=H^i(T_X)=0$ for all $i$.

\subsection{The smoothing equations.}
The hypersurface local models show that 
$\mathcal T^1=\mathcal Ext^1(\mathbb L_X,\mathcal O_X)$ is a line bundle on the reduced double locus and all higher local cotangent cohomology vanishes. On $C_e$, its restriction is
\begin{equation}\label{eq:dpnormal}
L_e=N_a\otimes N_{M(a)}\otimes\mathcal O_{C_e}(P_e)\simeq\mathcal O_{\mathbb P^1}(1),
\end{equation}
where the two normal lines are transported by the gluing. Indeed, away from the triples a perturbation of $xy=0$ transforms as the product of the two normal directions. Dividing $xyz$ by the coordinate $z$ along the double line permits a simple pole at the triple, giving $+P_e$. At a triple $p$ incident to $e,f,g$ the three fibers are identified with the common line $W_p=T_pC_e\otimes T_pC_f\otimes T_pC_g$. Transversality identifies the two normal fibers with the other two axis tangents, and $\mathcal O(P_e)|_p=T_p C_e$. In the local equation $xyz=0$ this is the common value of the perturbation. These are the only matching conditions: functions on the union of the three axes are exactly triples of one-variable functions with equal constant terms.

To determine the five common values simultaneously, work over $R=\mathbb Z_{(2)}$ with the standard model $\overline M_{0,5,R}$. Its boundary lines are copies of 
$\mathbb P^1_R$ with three disjoint sections $0,1,\infty$ and meet transversally over $R$. All gluing projectivities, normal lines and fiber identifications above are thus defined over $R$. This constructs the integral matching map directly; it does not require a mixed-characteristic moduli space of stable surfaces. On each line $H^0(L_e)$ is free of rank $2$, and evaluation at any two of the three marked sections is an isomorphism. Evaluation at all three therefore has a free rank-$1$ cokernel $Q_e$, compatibly with base change. The restrictions of a tuple of common values define
\[
\bigoplus_{j=1}^5 W_{p_j}\longrightarrow\bigoplus_e Q_e .
\]
In characteristic zero, the kernel is $H^0(\mathcal T^1)$: the values on each line must arise from a section, and that section is then unique.

Over $\mathbb F_2$, a $1$-dimensional space has just one nonzero vector. On 
$\mathbb P^1(\mathbb F_2)$, evaluation of linear forms at $0,1,\infty$ has image the triples with sum $0$. Hence the matrix of the reduced map, in row order $\min(e)=0,2,3,4,7$ and column order $p_1,\dots,p_5$, is
\[
\begin{pmatrix}
1&1&1&0&0\\
1&0&0&1&1\\
0&1&1&0&1\\
0&0&1&1&1\\
1&1&0&1&0
\end{pmatrix}.
\]
Viewed over $\mathbb Z$, this particular $0/1$ matrix has determinant $-3$. Its reduction is therefore invertible over $\mathbb F_2$, so the determinant of the matching map over $R$ is a unit. It follows that $H^0(\mathcal T^1)=0$ over $\mathbb C$. As equality of three values imposes two conditions at each triple, normalization gives $\chi(\mathcal T^1)=5\chi(\mathcal O_{\mathbb P^1}(1))-2\cdot5=0$. It follows that $H^1(\mathcal T^1)=0$. The local-to-global Ext spectral sequence now gives 
$\operatorname{Ext}^i_X(\mathbb L_X,\mathcal O_X)=0$ for every $i$.

\subsection{Inertia and the virtual class.}
An automorphism of $X$ lifts to its normalization and is exactly an automorphism preserving the pairings and the corner triples, since the three marked points determine each gluing projectivity. The automorphisms of $Y$ act as $S_5$ on the labels: the five sets of four pairwise disjoint boundary curves are the stars of the five labels, for a family of four pairwise intersecting two-element subsets has a common label. The action on the stars is faithful: fixing all stars fixes each boundary line, and blowing down four disjoint lines gives an automorphism of $\mathbb P^2$ fixing a frame. Conversely, every label permutation acts on $\overline M_{0,5}$.

View each label pair as an edge on five vertices. The two edges in a glued pair share a vertex; orient both out of that vertex. In cyclic order $(0,1,2,4,3)$ each vertex points to its first and second successors. Among these two neighbors, the first is the one pointing to the other. A pairing-preserving permutation must therefore preserve the successor operation and is a rotation. The rotation $(0\,1\,2\,4\,3)$ acts on the corner triples by $(p_1\,p_3\,p_4\,p_2\,p_5)$, so all five rotations descend and $\operatorname{Aut}(X)=\mu_5$.

Since $X$ is Gorenstein, it is its own canonical covering stack. By Lemma~\ref{lem:isolated} and the Ext vanishing above, the whole component is $B\mu_5$ and the natural obstruction theory is zero. Thus
\[
 [B\mu_5]^{\mathrm{vir}}=[B\mu_5],\quad \int_{[B\mu_5]^{\mathrm{vir}}}1=\frac15 .
\]
There is no smoothing in this component. In particular, $\mathcal T^1|_{C_e}=\mathcal O(1)$ is incompatible with $d$-semistability.

\section{Products of stable curves}\label{sec:product_curve}
Fix $g,h\geq2$ with $g\ne h$. Let $M$ be the connected component of the KSBA moduli stack containing a product $C\times D$ of smooth curves of genera $g,h$ respectively. The product theorem of Bhatt--Ho--Patakfalvi--Schnell \cite[Theorems 1.1--1.2]{BHPS} gives an isomorphism of stacks
\[
 B:=\overline{\mathcal M}_g\times\overline{\mathcal M}_h\xrightarrow{\ \sim\ }M.
\]
The smooth factors are indecomposable and their genera differ, so they are not deformation equivalent. Thus the entire component, including the nodal products, is smooth and proper of dimension $3(g-1)+3(h-1)$. Products of nodal curves are Gorenstein and locally complete intersection: when both factors are singular, the completed local ring is $\CC[\![x,y,u,v]\!]/(xy,uv)$, a complete intersection; elsewhere it is regular or a hypersurface. The universal product is a flat lci family, since each universal curve is flat and lci and these properties are preserved by base change and composition. The canonical stack is the surface itself. The numerical invariants are
\[
 \chi(\OO_{C\times D})=(g-1)(h-1),\quad  K_{C\times D}^2=2(2g-2)(2h-2)=8(g-1)(h-1).
\]

\begin{proposition}
Write $\mathbb E_i$ for the Hodge bundle on $\overline{\mathcal M}_i$ and $T_i$ for its ordinary tangent bundle, including node-smoothing directions. The obstruction bundle of the natural surface deformation theory on $B$ is
\[
 \mathrm{Ob}_B=(T_g\boxtimes\mathbb E_h^\vee)\oplus(\mathbb E_g^\vee\boxtimes T_h),
 \qquad 
 [B]^{\vir}=c_{\mathrm{top}}(\mathrm{Ob}_B)\cap[B]=0
\]
in rational Chow.
\end{proposition}
\begin{proof}
Let $p_i:\mathcal C_i\to\overline{\mathcal M}_i$ be the universal stable curve, and put
\[
A_i=Rp_{i*}R\mathcal Hom(\mathbb L_{\mathcal C_i/\overline{\mathcal M}_i},\OO_{\mathcal C_i}),
\quad 
B_i=Rp_{i*}\OO_{\mathcal C_i}.
\]
Stable curves have no infinitesimal automorphisms. Their cotangent complexes have local cotangent cohomology only in degrees $0$ and $1$, the latter supported at the nodes; the local-to-global spectral sequence therefore gives no global cotangent cohomology above degree $1$. Universality identifies $\mathcal H^1(A_i)=T_i$. Proper base change and duality give $A_i\simeq T_i[-1]$, $\mathcal H^0(B_i)=\OO$, and $\mathcal H^1(B_i)=\mathbb E_i^\vee$.

For $p:\mathcal C_g\times\mathcal C_h\to B$, the relative cotangent complex is the direct sum of the pullbacks from the factors. Tensoring perfect complexes, then applying the relative K\"unneth formula, gives the shifted tangent complex of the surface family:
\[
 Rp_*R\mathcal Hom(\mathbb L_p,\OO)[1]
 \simeq \bigl((A_g\boxtimes B_h)\oplus(B_g\boxtimes A_h)\bigr)[1].
\]
Consequently, its degree-$0$ cohomology is $T_B$ and its degree-$1$ cohomology is the bundle displayed above; it has no other cohomology. No splitting of $B_i$ into its cohomology bundles is required. The Kodaira--Spencer map identifies $T_B$ with actual first-order surface deformations by the product theorem. Thus \eqref{eq:ks} is a perfect obstruction theory on the smooth stack $B$. One calculates:
\begin{equation*}
\text{virtual dimension}=3(g-1)+3(h-1)-\bigl(3(g-1)h+3(h-1)g\bigr)=-6(g-1)(h-1)<0,
\end{equation*}
which implies vanishing of the virtual class.
\end{proof}

For example, $g=2,h=3$ gives an open-and-closed KSBA component with $(K^2,\chi)=(16,2)$, ordinary dimension $9$, obstruction rank $21$, and virtual dimension $-12$.

\section{Gorenstein stable surfaces with $K^2=1$}\label{sec:Ksquare1}
Here we consider $b=2$ or $3$. Consider the stack of all Gorenstein stable surfaces with $K^2=1$, $\chi(\OO)=b$, denoted by 
$$\mathcal G_b.$$ 
Each is the full index-one locus for its invariants, open in the stack allowing larger indices. Nonnormal surfaces occur, but all fibers are irreducible. Indeed, $K_S$ is ample Cartier and $S$ is reduced. Writing its irreducible components as $S_i$, one has $1=K_S^2=\sum_i (K_S|_{S_i})^2$, and each summand is a positive integer.

\begin{proposition}\label{prop:weighted-examples}
The two stacks are smooth and irreducible, and their canonical-cover obstruction theories give
\[
 [\mathcal G_2]^{\vir}=[\mathcal G_2]\in A_{18}(\mathcal G_2)_{\mathbb Q},
 \qquad
 [\mathcal G_3]^{\vir}=[\mathcal G_3]\in A_{28}(\mathcal G_3)_{\mathbb Q}.
\]
Both classes are {\em nonzero}.
\end{proposition}

\begin{proof}
Franciosi--Pardini--Rollenske \cite[Theorem~3.3 and Corollaries~3.4--3.5]{FPR} show that these entire Gorenstein loci are irreducible of the indicated dimensions, and classify every geometric fiber $S$ by its canonical ring. For $b=3$, $S$ is a degree-$10$ hypersurface in the smooth locus of $\PP(1,1,2,5)$; for $b=2$, it is a complete intersection of degrees $(6,6)$ in the smooth locus of $\PP(1,2,2,3,3)$. In both cases $K_S=\OO_S(1)$. In particular, every fiber, including every singular fiber in this index range, is lci, and its canonical covering stack is just $S$.

Write $P$ for the indicated weighted ambient space. The cotangent complex dual is represented in degrees $0$ and $1$ by
\[
  [T_P|_S\longrightarrow N_{S/P}], 
  \quad 
  N_{S/P}=\OO_S(10)\quad\text{or}\quad\OO_S(6)^{\oplus2}.
\]
The weighted homogeneous complete-intersection ring is Cohen--Macaulay of dimension $3$; therefore $H^1(\OO_S(k))=0$ for all $k$. In particular $H^1(N_{S/P})=0$. The Euler sequence on the smooth ambient locus restricts to
\[
 0\longrightarrow\OO_S\longrightarrow\bigoplus_i\OO_S(w_i)
 \longrightarrow T_P|_S\longrightarrow0,
\]
where $w_i$ are the coordinate weights. The dual of its map on $H^2$ from the first term to the second is
\[
 \bigoplus_iH^0(\OO_S(1-w_i))\longrightarrow H^0(\OO_S(1)).
\]
It is an isomorphism: only the weight-$1$ coordinates contribute on the left, and those coordinates are precisely a basis on the right. Consequently $H^2(T_P|_S)=0$. The long exact sequence for the displayed two-term tangent complex proves $\Ext^2_S(\mathbb L_S,\OO_S)=0$; also $H^2(N_{S/P})=0$ by duality, hence $\Ext^{\ge3}_S(\mathbb L_S,\OO_S)=0$. Stability in characteristic zero gives $\Ext^0=0$.

The universal family on this open locus is flat and lci. Since lci deformations are Gorenstein, its infinitesimal deformation problem is the surface deformation problem in \eqref{eq:ks}. The vanishing of $\Ext^2$ gives smoothness, and the Kodaira--Spencer comparison identifies $E$ with the ordinary cotangent bundle. The resulting fundamental class is nonzero in top-dimensional rational Chow.
\end{proof}

Let $Z_b$ be the reduced closure of $\mathcal G_b$ in a proper KSBA moduli compactification. Since $Z_b\setminus\mathcal G_b$ has dimension less than $10b-2$, Localization sequence in Chow makes $[Z_b]$ the unique extension of $[\mathcal G_b]$ in $A_{10b-2}(Z_b)_{\mathbb Q}$. This does not extend the obstruction theory across the non-Gorenstein boundary.

\section{Fermat quotients of nonintegral volume}\label{sec:Fermat_quotient}

\begin{theorem}\label{thm:fermat-examples}
Let $p\ge5$ be prime, $Y=\{x_0^p+x_1^p+x_2^p+x_3^p=0\}\subset\PP^3$, and fix a primitive $p$th root of unity $\zeta$. The diagonal group 
$D=\mathbb F_p^4/\langle(1,1,1,1)\rangle$ acts on $Y$ by $x_j\mapsto\zeta^{u_j}x_j$. Set
\[
 h=(1,-1,2,-2),\quad G=\ker(h\cdot-:D\longrightarrow\mathbb F_p),\quad X=Y/G.
\]
The surface $X$ is stable, with Cartier index $p$, $K_X^2=(p-4)^2/p$, and $\chi(\OO_X)=1$. In the KSBA moduli stack with these invariants and $N$ (which is taken to be divisible by $p$), the residual gerbe $\mathcal C_p=B\operatorname{Aut}(X)$ is an open and closed proper component. Its natural index-one-cover obstruction theory is the zero complex. Hence
\[
 [\mathcal C_p]^{\vir}=[\mathcal C_p],
 \quad
 \deg[\mathcal C_p]^{\vir}=
 \begin{cases}
  1/20,&p=5,\\[2pt]
  1/(2p),&p\ge7.
 \end{cases}
\]
\end{theorem}

\begin{proof}
The character $h$ is well-defined modulo common scalars, and $|G|=p^2$. A fixed point of a diagonal element has support only on coordinates on which the entries of the element agree. An element of $G$ with three equal entries is scalar, since $h$ has no zero entry. Coordinate points are not on $Y$. Thus nontrivial stabilizers occur precisely at the points supported on a pair $i,j$. Each such coordinate line cuts $Y$ in $p$ points, comprising one orbit: the functional $u_i-u_j$ is nonzero on $G$, because it is not proportional to $h$. For the complementary pair $k,l$, represent an element of the stabilizer by $u_i=u_j=0$. Then $h_ku_k+h_lu_l=0$, so this stabilizer has order $p$. The two tangent coordinates on $Y$ have characters $u_k,u_l$, by transversality of the Fermat equation to the coordinate line. Their sum is nonzero for a nonidentity stabilizer element, since $h_k\ne h_l$. The determinant character is consequently faithful at each of the six quotient points. It follows from the cyclic quotient description of the canonical cover (kernel of the determinant) that $\mathfrak X=[Y/G]$ is the canonical index-one covering stack of $X$. It is smooth. The coarse quotient has klt singularities; the map $Y\to X$ is \'etale in codimension $1$. Adjunction and finite pullback give $K_Y=(p-4)\OO_Y(1)$, $K_X$ ample, and $K_X^2=p(p-4)^2/p^2$. This proves stability and the asserted Cartier index.

We compute the cohomology of $T_{\mathfrak X}$. In characteristic zero, it is $H^i(Y,T_Y)^G$. A monomial character of exponent vector $b$ with total degree divisible by $p$ is trivial on $G$ if and only if $b\bmod p$ belongs to the line $\mathbb F_p h$. For $j\ne0\bmod p$, the least positive residues of $jh$ sum to $2p$: each of its two opposite pairs sums to $p$. Thus no positive exponent vector of total degree $p$ belongs to this line modulo $p$.

For degree $1$ in tangent cohomology, the normal and Euler sequences yield the degree-$p$ part of the Jacobian ring
\[
 H^1(Y,T_Y)\simeq \bigl(\CC[x_0,x_1,x_2,x_3]/(x_0^{p-1},\ldots,x_3^{p-1})\bigr)_p.
\]
Indeed $H^1(\OO_Y(n))=0$ for all $n$ by the hypersurface sequence, and $H^1(T_{\PP^3}|_Y)=0$ by the Euler sequence: the relevant dual map $H^0(\OO_Y(p-5))^{\oplus4}\to H^0(\OO_Y(p-4))$ is multiplication by the coordinates, hence is onto. The image of ambient vector fields in the normal sections consists of the Jacobian directions. These identifications are equivariant, as the Fermat equation is invariant. An invariant surviving monomial would have $0\le b_i\le p-2$, $\sum b_i=p$. If $b\bmod p=0$, there is no such monomial; otherwise the preceding residue calculation rules it out. Thus $H^1(Y,T_Y)^G=0$.

For degree $2$, use Serre duality. The residue description of $K_Y$ identifies it with $\OO_Y(p-4)$ with the determinant character of the four diagonal coordinates: the Fermat equation has trivial character. The conormal sequence twisted by $K_Y$ and the vanishing $H^1(\OO_Y(-4))=0$ show that $H^0(\Omega_Y^1\otimes K_Y)$ is a quotient of $H^0(\Omega^1_{\PP^3}|_Y\otimes K_Y)$. By the Euler sequence, the latter is a subspace of sections written $m\,dx_j$ times that determinant character, where $m$ is a monomial of degree $p-5$. Their weight vector is
\[
  b=(1,1,1,1)+\deg_{\rm multi}(m)+e_j.
\]
It is positive with total degree $p$, so none is invariant. Exactness of invariants now gives $H^2(Y,T_Y)^G=0$. Likewise, a canonical form has weight 
$(1,1,1,1)+\deg_{\rm multi}(m)$ with $m$ of degree $p-4$; this proves $H^0(K_Y)^G=0$. Since $H^1(\OO_Y)=0$ and $\OO_X$ is the invariant direct summand of the finite pushforward, $\chi(\OO_X)=1$. Finally, $H^0(Y,T_Y)=0$ by ampleness of $K_Y$.

Thus the canonical-stack tangent complex is acyclic. Lemma~\ref{lem:isolated} gives the component $B\Aut(X)$ with virtual class its fundamental class.

To compute $|\Aut(X)|$, note that, by Lefschetz, $Y$ is simply connected. Removing its finitely many points with nontrivial stabilizer does not change its fundamental group. Thus the restriction $Y^\circ\to X^{\rm sm}$ is the universal cover. Every automorphism of $X$ lifts to $Y^\circ$; the analytic covering lift is algebraic by finite \'etale covering comparison and extends to $Y$ by normalization. Hence
\[
  \operatorname{Aut}(X)=N_{\operatorname{Aut}(Y)}(G)/G.
\]
The Picard group of $Y$ has no torsion (by simply connectedness, or the Kummer sequence), so $\OO_Y(1)$ is the unique $(p-4)$th root of $K_Y$. Every automorphism therefore extends linearly to $\PP^3$. The determinant of the Hessian of the Fermat equation is a nonzero constant times $(x_0 x_1 x_2 x_3)^{p-2}$. A projective linear symmetry must permute its four coordinate hyperplanes; hence $\operatorname{Aut}(Y)=D\rtimes S_4$. A permutation normalizes $G$ exactly when it takes $h$ to a nonzero scalar multiple. Because its entries are distinct, the permutation subgroup has the order of the multiplicative stabilizer of $\{\pm1,\pm2\}$ in $\mathbb F_p^\times$. This order is $4$ for $p=5$ and $2$ for $p\ge7$: a multiplier other than $\pm1$ would be $\pm2$ and would force $4\in\{\pm1,\pm2\}\bmod p$, which is impossible for these primes. Since $|D/G|=p$, the orders of $\operatorname{Aut}(X)$ are $20$ and $2p$, respectively. The atlas $\operatorname{Spec}\CC\to\mathcal C_p$ has that degree, giving the claimed degrees of the virtual classes.
\end{proof}

The nonintegral volume precludes a smooth fiber, so the smooth-surface Riemann--Roch expression for the virtual dimension does not apply.

\section{A rigid weighted hypersurface of degree 159}\label{sec:loop}
We next construct a proper fine KSBA moduli component of degree $1$ for the rational-volume functor.

Let $\mathcal P$ be the weighted projective stack of weights $(49,61,37,11)$, with coordinates $(x,y,z,u)$. Consider the following weighted homogeneous polynomial of degree $d=159$:
\[
 F=x^2y+y^2z+z^4u+u^{10}x.
\]
Define
$$\mathfrak X=(F=0)\subset\mathcal P.$$ 
Write $X$ for its coarse space. This is a hypersurface of the loop type introduced by Koll\'ar, and  we give the computations so that no classification is needed.

\begin{lemma}
The surface $X$ is KSBA stable, its canonical covering stack is $\mathfrak X$, and
\[
 \chi(\OO_X)=1,\qquad K_X^2=\frac{159}{49\cdot61\cdot37\cdot11}.
\]
\end{lemma}
\begin{proof}
All four terms of $F$ have weight $159$. Their exponent matrix is
\[
 A=\begin{pmatrix}2&1&0&0\\0&2&1&0\\0&0&4&1\\1&0&0&10\end{pmatrix},
 \qquad \det A=2\cdot2\cdot4\cdot10-1=159.
\]
There are no critical points with all coordinates nonzero: the logarithmic derivatives are the entries of $A^{\mathsf t}$ applied to the vector of the four displayed monomials. If a coordinate vanishes at a critical point, the derivative with respect to that coordinate forces the preceding coordinate in the loop to vanish, and so on. Thus the affine cone is smooth away from the origin, and $\mathfrak X$ is smooth. The weights are pairwise coprime, so the only nontrivial stabilizers occur at the coordinate points. The coarse surface is normal with isolated quotient singularities. Weighted adjunction gives
\[
 \omega_{\mathfrak X}=\OO_{\mathfrak X}(159-49-61-37-11)=\OO_{\mathfrak X}(1).
\]
Thus $K_X$ is ample and $\mathbb Q$-Cartier, and $X$ is stable. The local quotient types, in the indicated coordinate charts, are
\[
\begin{array}{|c|c|c|c|c|}
\hline
\text{point}&x&y&z&u\\ \hline
\text{type}&\frac1{49}(37,11)&\frac1{61}(49,11)&\frac1{37}(12,24)&\frac1{11}(6,4)\\
\hline
\end{array}
\]
Indeed, the term linear in a transverse variable at $x,y,z,u$ eliminates $y,z,u,x$, respectively. Reduce the other two weights modulo the chart order. Their sum in every column is $-1$ modulo that order, so the determinant character is faithful. The index-one covering germ is the smooth chart modulo the kernel of this character; hence the canonical map $\mathfrak X\to X^{\rm can}$ is an isomorphism on every chart. In particular, each singularity has index equal to its group order. These are not $T$-singularities: a non-Du Val cyclic $T$-singularity of index $r$ has order $dr^2$ with $d\ge1$. One may take $N$ divisible by all four weights.

Write $R=\CC[x,y,z,u]/(F)$ with the given grading. It is a $3$-dimensional Cohen--Macaulay hypersurface ring. The graded local-cohomology sequence gives $H^0(\mathfrak X,\OO(l))=R_l$ and $H^1(\mathfrak X,\OO(l))=0$ for all integers $l$. Serre duality gives $H^2(\mathfrak X,\OO(l))=R_{1-l}^{\vee}$. Since $R_1=0$, we have $H^1(\OO)=H^2(\OO)=0$. Exact pushforward to the coarse space gives the formula for $\chi$. Finally, $K_X^2$ is the self-intersection of $\OO_{\mathfrak X}(1)$, hence $159$ times the cube of the hyperplane class on the weighted projective stack, whose degree is $1/(49\cdot61\cdot37\cdot11)$.
\end{proof}

\begin{lemma}
The surface $X$ has trivial automorphism group, and 
$H^i(\mathfrak X,T_{\mathfrak X})=0$ for $i=0,1,2$.
\end{lemma}
\begin{proof}
The graded pieces $R_{11},R_{37},R_{49},R_{61}$ are each generated by the corresponding variable. There are precisely four degree-$159$ monomials before imposing $F$, namely its four summands. Indeed, if $49a+61b+37c+11e=159$, the possibilities for the residual integers are
\[
\begin{array}{|c|c|c|}
\hline
 a & b & 159-49a-61b\\\hline
 0&0,1,2&159,98,37\\
 \hline
 1&0,1&110,49\\
 \hline
 2&0,1&61,0\\
 \hline
 3&0&12\\
 \hline
\end{array}
\]
Solving $37c+11e$ for these residual integers gives one solution each for $159,37,110,0$, and none otherwise, by reduction modulo $11$. The four smaller graded pieces follow by inspection. Hence $\dim R_d=3$.

The weighted Euler sequence restricted to $\mathfrak X$ is
\[
 0\longrightarrow \OO_{\mathfrak X}\longrightarrow\bigoplus_{w\in\{49,61,37,11\}}\OO_{\mathfrak X}(w)
 \longrightarrow T_{\mathcal P}|_{\mathfrak X}\longrightarrow0.
\]
The cohomology calculation gives $H^{>0}(T_{\mathcal P}|_{\mathfrak X})=0$ and identifies $H^0(T_{\mathcal P}|_{\mathfrak X})$ with the $3$-dimensional space of diagonal scalings modulo the infinitesimal weighted scalar. In the normal sequence, the map to $H^0(\OO_{\mathfrak X}(d))$ sends a diagonal tangent vector to its derivative on $F$. In the monomial bases, it is $A$ modulo the weighted-scalar direction on the source and the relation $F$ on the target. Since $A(49,61,37,11)^{\mathsf t}=159(1,1,1,1)^{\mathsf t}$ and $A$ is invertible, the induced map is an isomorphism. The long exact normal sequence proves all three vanishings.

The reflexive canonical ring of $X$ is $R$. On the smooth canonical stack, $\omega=\OO(1)$ and $H^0(\OO(l))=R_l$, the corresponding sheaves on the coarse space agree with the reflexive powers in codimension $1$. Every automorphism of $X$ thus acts on this graded ring. Each of its four generator spaces is $1$-dimensional, so the action is diagonal. A diagonal transformation preserves $F$ up to a scalar. Multiply it by a weighted scalar to normalize the scalar to $1$. The resulting kernel of the map of four tori with exponent matrix $A$ has order $159$. It already contains the $159$ weighted scalars in $\mu_{159}$, since the weights have gcd $1$. Thus every such transformation is a weighted scalar, acting trivially on $X=\operatorname{Proj}R$.
\end{proof}

By Lemma~\ref{lem:isolated}, the connected KSBA component $M$ containing $X$ is a fine point. Its natural obstruction theory is zero, so
\[
[M]^{\vir}=[\Spec\CC],\qquad \deg[M]^{\vir}=1 .
\]

\section{Double planes and double quadrics}
\label{sec:double-covers}

Let 
$$\cM_b^{\mathrm{pl}}$$ 
be the stack of double covers of $\PP^2$ branched along smooth curves of degree $2b$, where $b\ge5$. Let 
$$\cM_{a,b}^{\mathrm{qd}}$$ 
be the stack of double covers of $Q=\PP^1\times\PP^1$ branched along smooth curves of bidegree $(2a,2b)$, where $a,b\ge3$. 
The two rulings are unordered when $a=b$; for $a\ne b$, choose $a<b$ to avoid listing the same family twice. Thus the target automorphisms are $\PGL_2\times\PGL_2$, with the factor interchange also allowed when $a=b$.

\begin{theorem}\label{thm:double-cover-families}
The stacks $\cM_b^{\mathrm{pl}}$ and $\cM_{a,b}^{\mathrm{qd}}$ are smooth irreducible KSBA moduli opens. They are not proper. Their numerical invariants, dimensions, and natural obstruction ranks are
\[
\begin{array}{|c|c|c|}
\hline
 &\cM_b^{\mathrm{pl}}&\cM_{a,b}^{\mathrm{qd}}\\\hline
K^2&2(b-3)^2&4(a-2)(b-2)\\
\hline
\chi(\OO)&1+\binom{b-1}{2}&(a-1)(b-1)+1\\
\hline
\dim&\binom{2b+2}{2}-9&(2a+1)(2b+1)-7\\
\hline
\rank\Ob&(b-2)(b-4)&(a-3)(b-1)+(a-1)(b-3)\\
\hline
\vdim&b^2+9b-16&2ab+6a+6b-12\\
\hline
\end{array}
\]
The quadric obstruction rank is positive precisely when $(a,b)\ne(3,3)$. On either stack $\cM$, let
\[
\pi:\mathcal S\longrightarrow\mathcal Y, \quad p:\mathcal Y\longrightarrow\cM
\]
be the universal cover and its target family, and define the trace line bundle $M$ by
\[
\pi_*\OO_{\mathcal S}=\OO_{\mathcal Y}\oplus M^{-1}.
\]
Then the natural surface obstruction bundle is
\begin{equation}\label{eq:double-global-ob}
\Ob_{\cM}=R^2p_*(T_{\mathcal Y/\cM}\otimes M^{-1}).
\end{equation}
The deck involution acts by $-1$ on this bundle, so the bundle is nontrivial whenever its rank is positive. The rational virtual classes are
\begin{equation}\label{eq:double-vfc-cases}
[\cM_b^{\mathrm{pl}}]^{\vir}=0,\quad 
[\cM_{a,b}^{\mathrm{qd}}]^{\vir}=
\begin{cases}
[\cM_{3,3}^{\mathrm{qd}}]\ne0,&(a,b)=(3,3),\\
0,&(a,b)\ne(3,3).
\end{cases}
\end{equation}
\end{theorem}

The following result will be useful.

\begin{lemma}\label{lem:formal}
Suppose a stable surface $S$ occurs in a smooth local family whose Kodaira--Spencer map is an isomorphism onto $T^1(S)$. Then its miniversal deformation space is smooth, and the family is locally versal.
\end{lemma}

\begin{proof}
Let $n=\dim T^1(S)$. A minimal complete local deformation ring has the form $R=\CC[\![x_1,\ldots,x_n]\!]/I$. The family induces $R\to\CC[\![t_1,\ldots,t_n]\!]$ with invertible linear part. The composite from $\CC[\![x_1,\ldots,x_n]\!]$ is an isomorphism by the formal inverse function theorem. Its kernel is zero, so $I=0$. This also proves local versality. For a parameter space with redundant smooth directions, first take a smooth local slice whose tangent map is an isomorphism.
\end{proof}

We prove the deformation and bundle statements first, then compute the Chow rings and virtual classes. 

\subsection{Invariants and all abstract deformations}

For a double cover $\pi:S\to Y$ defined by a line bundle $M$ and a smooth branch divisor $B\in|M^2|$, the Hurwitz formula and trace decomposition give
\[
K_S=\pi^*(K_Y+M),\quad \pi_*\OO_S=\OO_Y\oplus M^{-1}.
\]
For the plane, $M=\OO_{\PP^2}(b)$, so
\[
K_S=\pi^*\OO_{\PP^2}(b-3),\quad p_g(S)=\binom{b-1}{2},\quad q(S)=0.
\]
For the quadric, $M=\OO_Q(a,b)$, so
\[
K_S=\pi^*\OO_Q(a-2,b-2),\quad p_g(S)=(a-1)(b-1),\quad q(S)=0.
\]
These formulas prove the stated $K^2$ and $\chi$ values. In the indicated ranges, $K_S$ is ample, hence every surface is KSBA stable.

The key deformation calculation is the eigensheaf decomposition
\begin{equation}\label{eq:double-tangent-splitting}
\pi_*T_S=T_Y(-\log B)\oplus(T_Y\otimes M^{-1}).
\end{equation}
The two summands are respectively invariant and anti-invariant under the deck involution. Locally, this follows by writing the cover as $y^2=f$ and separating derivations into the two characters. The invariant derivations are precisely the vector fields on $Y$ preserving the branch ideal; the anti-invariant derivations give the second summand. See also \cite[\S2, Propositions~2.1--2.2]{CynkVanStraten}. The logarithmic tangent sequence is
\begin{equation}\label{eq:double-log-sequence}
0\longrightarrow T_Y(-\log B)\longrightarrow T_Y 
\longrightarrow\OO_B(B)\longrightarrow 0.
\end{equation}
Both targets are rigid, so $H^1(Y,T_Y)=0$.

For the plane, the Euler sequence twisted by $\OO(-b)$ shows that $H^1(T_{\PP^2}(-b))$ is the kernel of
\[
H^2(\OO(-b))\longrightarrow H^2(\OO(1-b))^{\oplus3}.
\]
Its dual is multiplication by the coordinates,
\[
H^0(\OO(b-4))^{\oplus3}\longrightarrow H^0(\OO(b-3)),
\]
which is surjective for $b\ge4$. Thus $H^1(T_{\PP^2}(-b))=0$. For the quadric,
\[
T_Q\otimes M^{-1}=\OO_Q(2-a,-b)\oplus\OO_Q(-a,2-b).
\]
Each factor in each exterior tensor product has negative degree when $a,b\ge3$, so K\"unneth gives $H^1(T_Q\otimes M^{-1})=0$. Consequently, 
\eqref{eq:double-tangent-splitting} and \eqref{eq:double-log-sequence} identify the actual surface tangent space as
\begin{equation}\label{eq:double-tangent-identification}
H^1(S,T_S)=\operatorname{coker}\bigl(H^0(Y,T_Y) \longrightarrow H^0(B,\OO_B(B))\bigr).
\end{equation}
This is the Kodaira--Spencer map obtained by moving the branch divisor and dividing by target automorphisms.

The branch divisors form a smooth open in their complete linear system. The covering stack is a gerbe with relative stabilizer $\mu_2$ over its quotient by the indicated target automorphism group. These quotients are smooth Deligne--Mumford stacks: the covers have ample canonical classes and therefore finite automorphism groups. Formula \eqref{eq:double-tangent-identification} is an isomorphism from their tangent spaces to all abstract surface deformations. Applying Lemma~\ref{lem:formal} to a smooth local parameter space proves that the abstract miniversal surface deformation ring is itself a power-series ring and that the covering family is locally versal.

There is also no loss of isomorphisms from remembering the cover. Indeed, all canonical sections come from $Y$, since
\[
H^0(S,K_S)=H^0(Y,K_Y+M)\oplus H^0(Y,K_Y)=H^0(Y,K_Y+M).
\]
The canonical morphism is therefore $\pi$ followed by the embedding of $\PP^2$ by $\OO(b-3)$, or of $Q$ by $\OO(a-2,b-2)$. Both are embeddings in the stated ranges. Thus the canonical image intrinsically recovers $Y$, and the canonical morphism recovers the double cover. Every surface isomorphism induces exactly an isomorphism of these covering data, including the deck automorphisms. The covering stack consequently maps representably and \'etale to KSBA moduli and is injective on geometric points; it is an open immersion.

The dimensions are the branch-linear-system dimensions minus the target automorphism dimensions:
\[
\dim\cM_b^{\mathrm{pl}}=\binom{2b+2}{2}-1-8,
\qquad
\dim\cM_{a,b}^{\mathrm{qd}}=(2a+1)(2b+1)-1-6.
\]
Irreducibility follows from the irreducibility of the smooth-branch open. For nonproperness, specialize a smooth branch curve to one with a single ordinary node and no other singularities. Such curves exist in these linear systems by imposing a node and applying Bertini away from it. The double cover then has one $A_1$ singularity and ample canonical class, so is a stable surface outside the smooth locus. Separatedness of KSBA moduli precludes a second, smooth stable limit.

\subsection{The obstruction bundle and its inertia}

There is no invariant obstruction summand. In fact $H^2(Y,T_Y)=0$, and the divisor sequence
\[
0\longrightarrow\OO_Y\longrightarrow\OO_Y(B) \longrightarrow\OO_B(B)\longrightarrow 0
\]
gives $H^1(B,\OO_B(B))=0$, since $H^1(Y,\OO_Y(B))=H^2(Y,\OO_Y)=0$. Sequence 
\eqref{eq:double-log-sequence} now implies $H^2(T_Y(-\log B))=0$. The eigensheaf decomposition therefore gives
\[
H^2(S,T_S)=H^2(Y,T_Y\otimes M^{-1}).
\]
The same construction works in families. Its fiber dimensions are constant, as computed below, so cohomology and base change gives the locally free sheaf \eqref{eq:double-global-ob}. In particular, this formula keeps the twists from line bundles on the parameter space.

For the plane, Serre duality and the Euler sequence give
\begin{align*}
H^2(\PP^2,T_{\PP^2}(-b)) &\simeq H^0(\PP^2,\Omega^1_{\PP^2}(b-3))^\vee,\\
h^2(\PP^2,T_{\PP^2}(-b)) &=3\binom{b-2}{2}-\binom{b-1}{2} =(b-2)(b-4).
\end{align*}
On a chart where $M=\OO_{\PP^2}(b)\otimes p^*N$, the obstruction bundle is the fixed vector space above tensored with $N^{-1}$, with its natural coordinate-change action.

For the quadric, K\"unneth identifies the fiber as
\begin{align*}
H^2(Q,T_Q(-a,-b))= H^1(\PP^1,\OO(2-a))\otimes H^1(\PP^1,\OO(-b))\oplus H^1(\PP^1,\OO(-a))\otimes H^1(\PP^1,\OO(2-b)).
\end{align*}
Its dimension is
\[
(a-3)(b-1)+(a-1)(b-3)=2(a-2)(b-2)-2.
\]
When $M=\OO_Q(a,b)\otimes p^*N$, tensor this expression by $N^{-1}$. If $a=b$, the interchange of the rulings exchanges the two displayed summands, with their natural cohomological linearization.

The deck involution acts by $-1$ on the trace summand $M^{-1}$ and hence on every obstruction fiber. A positive-rank bundle with this stabilizer action cannot be isomorphic to a trivial bundle on the unrigidified surface stack. Thus every positive-rank obstruction bundle in these families is nontrivial on the surface stack.

The deformation comparison and constant obstruction ranks allow us to apply (\ref{eq:ks}) and its Euler-class formula \eqref{eq:euler} to the universal surface family. Subtracting the obstruction ranks from the dimensions proves the virtual dimension formulas in 
Theorem~\ref{thm:double-cover-families}.

Representative cases, including the rank-zero exception, are
\[
\begin{array}{|c|r|r|r|r|r|}
\hline
\text{family}&K^2&\chi(\OO)&\dim&\rank\Ob&\vdim\\\hline
\text{plane},\ b=5&8&7&57&3&54\\
\hline
\text{plane},\ b=6&18&11&82&8&74\\
\hline
\text{plane},\ b=7&32&16&111&15&96\\
\hline
\text{quadric},\ (a,b)=(3,3)&4&5&42&0&42\\
\hline
\text{quadric},\ (a,b)=(3,4)&8&7&56&2&54\\
\hline
\text{quadric},\ (a,b)=(3,5)&12&9&70&4&66\\
\hline
\text{quadric},\ (a,b)=(4,4)&16&10&74&6&68\\
\hline
\end{array}
\]
The degree-$10$ double planes and the $(6,8)$ double quadrics have the same surface invariants and virtual dimension but different ordinary dimensions and obstruction ranks. They give distinct opens in the smooth KSBA locus; their canonical images are respectively a Veronese plane and a rational scroll.

\subsection{The rational Chow rings and virtual-class vanishing}

\begin{proposition}\label{prop:double-chow}
The rational Chow rings of both smooth covering stacks are $\QQ$. Consequently, the virtual classes in Theorem~\ref{thm:double-cover-families} vanish whenever the obstruction rank is positive.
\end{proposition}
\begin{proof}
First consider plane curves of degree $d=2b$. Work with the $\SL_3$ quotient of the projective space of smooth forms. Equivariant localization and the projective bundle formula show that its rational Chow ring is generated by the parameter hyperplane class $t$ and the Chern classes $c_2,c_3$ of the standard rank-three representation. On the universal plane, put $H=c_1(\OO(1))$. The projective bundle relation is
\[
H^3+c_2H+c_3=0.
\]
The universal gradient is nowhere zero: a common zero of the partial derivatives would lie on the branch curve by Euler's identity and would be a singular point. Put $v=d-1$. The gradient is a section of the rank-$3$ bundle whose top Chern class is
\[
(vH+t)^3+c_2(vH+t)-c_3.
\]
This class is $0$. Reducing modulo the projective-bundle relation and comparing coefficients in the free basis $1,H,H^2$ gives first $3v^2t=0$, hence $t=0$, and then
\[
v(1-v^2)c_2=0,\qquad -(v^3+1)c_3=0.
\]
All coefficients are nonzero in the present range, so $c_2=c_3=0$. The rational Chow ring is therefore $\QQ$.

For the quadric case, write $(d,e)=(2a,2b)$ and first order the rulings. Use the $\SL_2\times\SL_2$ quotient of the projective space of smooth bidegree-$(d,e)$ forms. Its rational Chow ring is generated by $t,c,\delta$, where $t$ is the parameter hyperplane class and $c,\delta$ are the second Chern classes of the two standard rank-$2$ representations. On the universal quadric, let $H,J$ be the hyperplane classes; then
\[
H^2=-c,\qquad J^2=-\delta.
\]
The first jet of the universal branch section is nowhere zero. The jet sequence, together with the splitting of the relative cotangent bundle of the product of projective lines, computes its top Chern class as
\begin{equation}\label{eq:quadric-jet}
0=(t+dH+eJ)(t+(d-2)H+eJ)(t+dH+(e-2)J).
\end{equation}
Only the jet exact sequence and multiplicativity of Chern classes are used; no splitting of the jet bundle is required. The coefficient of $HJ$ in \eqref{eq:quadric-jet} is
\[
2(3de-2d-2e+2)t,
\]
so $t=0$. The coefficients of $H$ and $J$ then give
\[
\begin{pmatrix}
 d^2(d-2)& e\bigl((3d-2)e-4d+4\bigr)\\
 d\bigl((3d-4)e-2d+4\bigr)&e^2(e-2)
\end{pmatrix}
\begin{pmatrix}c\\\delta\end{pmatrix}=0.
\]
The determinant of this matrix is
\[
-8de(d-1)(e-1)(de-d-e+2),
\]
which is nonzero for $d,e\ge6$. Hence $c=\delta=0$, proving the Chow assertion on this quotient.

Passing from the special linear groups to the projective linear groups introduces finite central gerbes and does not change rational Chow groups. The covering stack is a gerbe with relative stabilizer $\mu_2$ over the corresponding branch quotient, which likewise leaves rational Chow unchanged. When $a=b$, the degree-$2$ cover ordering the rulings has injective rational pullback by push--pull; its positive-codimension Chow groups vanish, so the same holds after forgetting the order. This proves the Chow-ring assertion. If $r=\rank\Ob>0$, then $c_r(\Ob)=0$, and \eqref{eq:euler} gives virtual-class vanishing. For $(a,b)=(3,3)$, instead, $\Ob=0$ and $c_0(0)=1$. Hence $[\cM_{3,3}^{\mathrm{qd}}]^{\vir}=[\cM_{3,3}^{\mathrm{qd}}]$. This class is nonzero: the stack is nonempty, smooth and irreducible of dimension $42$, and capping with its fundamental class identifies $A^0=\QQ$ with $A_{42}$. This proves \eqref{eq:double-vfc-cases} and Theorem~\ref{thm:double-cover-families}.
\end{proof}

\end{document}